\documentclass[11pt,a4paper,
fleqn,reqno]{amsart}
\usepackage[T1]{fontenc}
\usepackage[utf8]{inputenc}
\usepackage[english]{babel}
 \usepackage{csquotes}
\usepackage{graphicx}                      %
\usepackage[font=small]{quoting}
\usepackage{float}
\usepackage[top=1.0in,bottom=1.5in,left=1.0in,right=1.0in]{geometry}
\usepackage{verbatim}
\usepackage{color}
\usepackage{xcolor}
\usepackage{amsmath,amsthm,amsfonts,amssymb}
\usepackage{comment}
\usepackage{hyperref}

\hypersetup{colorlinks,linkcolor={black}, citecolor={black},urlcolor={black}}
\usepackage{enumitem}
\usepackage{mathtools}
\usepackage{wasysym}
\usepackage[url=false,doi=false,isbn=false, giveninits=true, 
style=
numeric,maxbibnames=99]{biblatex}
\newtheorem{thm}{Theorem}[section]
\newtheorem{lem}[thm]{Lemma}
\newtheorem{cor}[thm]{Corollary}
\newtheorem{prop}[thm]{Proposition}

\theoremstyle{definition}
\newtheorem{rem}{Remark}[section]

\theoremstyle{definition}

\usepackage{esint}

\usepackage{amsmath}

\def\p{\partial}

\def\p{\partial}

\def\s{\sigma}

\def\De{\Delta}

\def\<{\langle}
\def\>{\rangle}

\def\De{\Delta}

\def\RR{\mathbb{R}}

\def\SS{\mathbb{S}}

\def\p{\partial}

\def\s{\sigma}

\def\Rn{\mathbb R^n}

\def\eps{\varepsilon}

\def\d{\mathrm{d}}

\DeclareMathOperator{\dive}{div}

{\left\{\begin{array}{@{}l@{}}}{\end{array}\right.}
\patchcmd{\abstract}{\scshape\abstractname}{\textbf{\abstractname}}{}{}
\makeatletter
\def\@makefnmark{}
\makeatother

\makeatletter
\@namedef{subjclassname@2020}{%
  \textup{2020} Mathematics Subject Classification}
\makeatother

\numberwithin{equation}{section}
\numberwithin{exa}{section}

\begin{document}
\title[The sharp fractional Minkowski inequality]{The sharp fractional Minkowski inequality for convex bodies}

\author[E. Cinti]{Eleonora Cinti}
\address[E. Cinti]{Dipartimento di Matematica,
Alma Mater Studiorum Università di Bologna,
piazza di Porta San Donato, 5 40126 Bologna, Italy}
\email{\href{mailto:eleonora.cinti5@unibo.it}  {eleonora.cinti5@unibo.it}}

\author[E. Merlino]{Enzo Maria Merlino}
\address[E. Merlino]{Dipartimento di Matematica,
Alma Mater Studiorum Università di Bologna,
piazza di Porta San Donato, 5 40126 Bologna, Italy}
\email{\href{mailto:enzomaria.merlino2@unibo.it}{enzomaria.merlino2@unibo.it}}

\author[L. Weng]{Liangjun Weng}
\address[L. Weng]{Centro di Ricerca Matematica Ennio De Giorgi, Scuola Normale Superiore, Pisa, 56126, Italy}
\email{\href{mailto:liangjun.weng@sns.it}  {liangjun.weng@sns.it}}

\date{}

\begin{abstract}
We establish the optimal constant for  fractional Minkowski inequality for convex bodies by Cabr\'e, Cozzi and Csat\'o in [Ann. Inst. H. Poincaré C Anal. Non Linéaire 40 (2023), no. 1, 185--214.], with equality holding if and only if the convex body is a ball. A key ingredient is a monotonicity formula for the total fractional mean curvature along a locally constrained inverse mean curvature flow.
\end{abstract}
\maketitle

\section{Introduction}

Let $K\subset\Rn$ be a convex body, namely a compact convex subset of $\Rn$ with nonempty interior, $ n\geq2$, and let $s\in(0,1)$. We denote $\mathrm{d}\s$ for the surface area measure on $\p K$ and $|\p K|$ for its surface area.  The notion of the fractional perimeter was introduced by Caffarelli, Roquejoffre and Savin
in \cite{Caffarelli-Roquejoffre-Savin2010} as 
\begin{eqnarray*}
\mathrm{Per}_s(K) \coloneqq s \int_K \int_{\mathbb{R}^n \setminus K} \frac{dx dy}{|x-y|^{n+s}}.
\end{eqnarray*}
By \cite[Theorem 2.2.5, p.~84]{Schneider14}, we know that $\mathcal{H}^{n-1}$-almost every point $x\in\p K$ is regular,
i.e., admits a unique unit outer normal $\nu(x)$. At  such a point $x\in\p K$, the fractional mean curvature is defined by 
\begin{eqnarray} \label{eq:H}
 H_s(x)=s\operatorname{P.V.}  \int_{\Rn}
 \frac{\mathbf 1_{K^c}(y)-\mathbf 1_K(y)}{|x-y|^{n+s}}
  \mathrm{d}y .
\end{eqnarray}
Here and below, the principal value is taken by removing $B_\eps(x)$ and letting $\eps\downarrow0$.  For a convex body, the limit in \eqref{eq:H} is nonnegative, possibly infinite, and $H_s\in L^1(\p K)$ by Lemma \ref{lem:continuity}.

In \cite[Theorem 1.3]{CCC23}, Cabr\'e, Cozzi and Csat\'o  established a fractional Michael--Simon Sobolev inequality, and as a consequence, they obtained a fractional Minkowski inequality for convex bodies with a rough constant $C\coloneqq C(n,s)$
\begin{eqnarray}\label{eq:CCC}
\int_{\p K} H_s \mathrm{d}\s \geq C |\p K|^{\frac{n-1-s}{n-1}}  ,    
\end{eqnarray} see \cite[Eq. (1.13) for $\alpha=s$]{CCC23}. 
The question of the optimal constant for \eqref{eq:CCC}  was raised in \cite[p. 190]{CCC23}.

In dimension two, D\"ohrer and Dohmen \cite[Theorem 1.3]{DD26} stated a sharp inequality for the $p$th power of the fractional mean curvature for every $p\geq1$. The case $p=1$ yields the optimal constant for \eqref{eq:CCC} in the plane case.

\smallskip 
In this paper, we establish the optimal constant in \eqref{eq:CCC} for all dimensions $n\geq 2$. Namely, we prove 
\begin{thm}\label{thm:sharp}
Let $K\subset\Rn$ be a convex body, $n\geq 2$ and $s\in(0, 1)$, then
\begin{eqnarray}
\int_{\p K} H_s \d\s \geq 
 \frac{2^{1-s}\pi^{(n-1)/2}\Gamma((1-s)/2)}{\Gamma((n-s)/2)}
 |\SS^{n-1}|^{\frac{s}{n-1}}|\p K|^{\frac{n-1-s}{n-1}} .
 \label{eq:sharp}
\end{eqnarray}
Equality holds if and only if $K$ is a ball. \end{thm}

We briefly comment on the role of convexity in Theorem \ref{thm:sharp} and its connection with the classical Minkowski inequality.
\begin{rem} \
\begin{enumerate}[label=(\arabic*), leftmargin=*, labelindent=0pt]

\item Our Theorem \ref{thm:sharp} can recover the classical Minkowski inequality with an optimal constant. Indeed, for a smooth convex body $K\subset \RR^n$, as $s \to 1^-$, with our normalization, the fractional mean curvature satisfies 
\begin{eqnarray}\label{eq:limit-classical}
(1-s) H_s(x) \to \frac {|\SS^{n-2}|} {n-1}   H(x),\qquad  x\in \p K, 
\end{eqnarray} where $H\coloneqq\sum_i \kappa_i$ is the sum of the principal curvatures. See, e.g., \cite[Lemma A.1]{Davila-delPino0-Weijuncheng-2018-JDG} for \eqref{eq:limit-classical}. Multiplying \eqref{eq:sharp} by $1-s$ and letting $s\to1^-$, we recover, in view of \eqref{eq:limit-classical}, that  
\begin{eqnarray}\label{eq:classical-Minkowski}
 \int_{\p K}H \mathrm{d}\s
 \geq (n-1)|\SS^{n-1}|^{\frac1{n-1}}
 |\p K|^{\frac{n-2}{n-1}} .
\end{eqnarray}

\item  The role of convexity in Theorem \ref{thm:sharp} differs remarkably in the two aspects. In the classical case, a well-known and long-standing conjecture in the community asserts that \eqref{eq:classical-Minkowski} holds for every smooth bounded domain $K\subset\Rn$ with $H\geq0$ on $\p K$; see, e.g., \cite{GL09,AFM2022,Glaudo-2022,CEK-IMRN}, etc. For two dimensional surfaces in $\RR^3$, this was recently shown by Li--Li \cite[Corollary 1.2]{LL26}, Fogagnolo--Mazzieri \cite[Corollary 1.2]{FM26}, and Luo--Wei \cite[Corollary 1.2]{LW26}.

In the fractional case, however, the convexity assumption in Theorem \ref{thm:sharp} cannot
in general be weakened, say by  $H_s\geq 0$. Indeed, for each $s\in(0,\frac{n-1}n)$, Julin and Palatucci \cite[Theorem 2.1]{JP26} constructed a sequence of bounded open sets $E_j\subset\Rn$ with smooth boundaries such that
\begin{eqnarray*}
H_s^{E_j}\geq 0 \qquad\text{on }\p E_j,\qquad \text{ and }\qquad  \frac{\int_{\p E_j}H_s^{E_j} \mathrm{d}\s} {|\p E_j|^{\frac{n-1-s}{n-1}}} \to 0 \quad \text{ as } j\to +\infty. 
\end{eqnarray*} 
Therefore, $H_s\geq0$ alone does not suffice for \eqref{eq:sharp}.

\end{enumerate}
\end{rem}

Among convex bodies with fixed surface area, we know that balls maximize the fractional perimeter $\mathrm{Per}_s(K)$ (see, \cite[Theorem~1.1]{Frank} and also \cite[Theorem 1.1]{FLZ}). Hence, as an application of Theorem \ref{thm:sharp}, we obtain another sharp fractional Minkowski inequality in terms of $\mathrm{Per}_s(K)$, which is a weaker form compared with \eqref{eq:sharp}.
\begin{cor}\label{cor:sharp-minkowski-ineq-fractional}
Let $K\subset\RR^n$ be a convex body, $n\geq2$, and $s\in(0,1)$. Then
\begin{eqnarray}
\int_{\p K} H_s \d \s \geq  (n-s)\mathrm{Per}_s (B_1)^{\frac1{n-s}}
\mathrm{Per}_s (K)^{\frac{n-1-s}{n-s}} .
 \label{eq:target}
\end{eqnarray}
Equality holds if and only if $K$ is a ball.
\end{cor}

We sketch the proof idea of Theorem \ref{thm:sharp} to conclude the introduction. We denote the total fractional mean curvature of $K$ by
\begin{eqnarray}
 I_s(K)\coloneqq \int_{\p K}H_s \mathrm{d}\s .   \label{eq:defn-H-s-total}
\end{eqnarray} 
Theorem \ref{thm:sharp} says that balls uniquely minimize $I_s(K)$ among convex bodies $K\subset \RR^n$ with fixed surface area; by scaling, we may assume that $|\p K|=|\p B_R|$ for some ball $B_R$ centered at the origin with radius $R>0$. This naturally motivates us to deform $K$ into a ball while preserving its surface area and monotonically decreasing $I_s(K)$. Following the approach of Guan and Li \cite{GL09} (see also  \cite{GL21}, among  others) to prove quermassintegral inequalities, we use the area preserving normalization of the inverse mean curvature flow to act as such a deformation path, which we describe in detail now. Let $K_t\subset\RR^n$ be a family of convex bodies with smooth boundary $\p K_t$, which is given by the embeddings $x:\SS^{n-1}\times[0, T)\to \RR^n$ and satisfying 
\begin{eqnarray}\label{eq:local}
 \p_t x=\left(\frac{n-1}{H}-u\right)\nu,
\end{eqnarray}
where $\nu$ is the unit outward normal and $u=x \cdot \nu$ is the support function. For a smooth strictly convex initial body $K_0=K$,  flow \eqref{eq:local} exists for all time and converges smoothly to a sphere of radius $R$, by the results of Gerhardt
\cite{Gerhardt1990} and Urbas \cite{U91}.

The next key ingredient is a monotonicity formula
\eqref{eq:decrease} (see also a complete form \eqref{eq:exact-dissipation}) along flow \eqref{eq:local} in Section \ref{sec:application}, which we establish by computing the first variation of $I_s(K_t)$ with some integral identities derived in Section \ref{sec:geometry} and a fractional higher order Minkowski formula in Lemma \ref{lemma:minkowski-formula}.  In particular, we derive
\begin{eqnarray}\label{eqn:intro-monotone}
 \frac{\mathrm{d}}{\mathrm{d}t}I_s(K_t) \leq -\frac{s(1+s)}{2(n-1) }  
 \iint_{\p K_t\times \p K_t} \left|\nu(x)-\nu(y)
 -2\frac{(x-y)\cdot\nu(x)}{|x-y|^2}(x-y)\right|^2
 W \mathrm{d}\s_y\mathrm{d}\s_x ,
\end{eqnarray} where $W$ is given by \eqref{eqn:defn-Z-W} and is nonnegative by convexity. Such a monotonicity formula also plays a crucial role in the characterization of equality.

Consequently, it follows from \eqref{eqn:intro-monotone} that 
\begin{eqnarray*}
 I_s(K_0) \geq I_s(K_t)\to I_s(B_R)
 \qquad \text{ as }t\to +\infty,
\end{eqnarray*} together with $|\p K_t|=|\p K_0|$ for all $t\geq 0$ along flow \eqref{eq:local},  we prove \eqref{eq:sharp} for smooth strictly convex bodies $K_0\subset \RR^n$. We then extend the inequality \eqref{eq:sharp} to arbitrary convex bodies by a standard approximation.

Finally, to characterize the equality in \eqref{eq:sharp}, we carefully analyze the square remainder in \eqref{eqn:intro-monotone} to establish the rigidity. In the classical local setting, the monotonicity of the total mean curvature along flow \eqref{eq:local} follows from the Cauchy--Schwarz inequality $|A|^2\geq \frac{ H^2}{n-1}$, where $|A|^2 \coloneqq \sum_{i} \kappa_i^2$ is the squared norm of the second fundamental form. Equality holds at a point if and only if it is an umbilical point; see also Remark \ref{remark-local-limit-montonicity-formula}. In the fractional setting, the square term on the right-hand side of \eqref{eqn:intro-monotone} admits a natural and simple geometric interpretation. Indeed, for a smooth strictly convex body, this square term vanishes if and only if $\nu(x)-\nu(y)$ is parallel to $x-y$ for any two distinct points $x,y\in\p K$. This condition characterizes spheres and can be viewed as a natural nonlocal analogue of the umbilicity condition in the classical setting.

\section{Preliminaries}\label{sec:geometry}
 In what follows, a smooth hypersurface is strictly convex if all its principal curvatures are positive. Unless otherwise specified, the double integrals below are taken over $\p K\times\p K$. For a bounded smooth domain $K$ and distinct $x,y\in\p K$, we denote 
\begin{eqnarray}
 q_s(x) \coloneqq \int_K
 \frac{(x-y)\cdot\nu(x)}{|x-y|^{n+s}} \mathrm{d}y ,
 \label{eqn-defn-q-s}
 \end{eqnarray} and 
 \begin{eqnarray}\label{eqn:defn-c}
 c=c(x,y) \coloneqq \frac{(x-y)\cdot\nu(x)}{|x-y|} .  
\end{eqnarray}
With our normalization, \cite[Eqs.~(1.7)--(1.8)]{CCC23} yields
\begin{eqnarray*}
    H_s(x)= 2\int_{\p K} \frac{(y-x)\cdot\nu(y)}{|x-y|^{n+s}} d\s_y, 
\end{eqnarray*} and it follows 
\begin{eqnarray}
 \frac{I_s(K)}2=\iint\frac{(y-x)\cdot\nu(y)}{|x-y|^{n+s}}
  \mathrm{d}\s_y \mathrm{d}\s_x .
 \label{eq:boundary-0}
\end{eqnarray}
The boundary integral is absolutely convergent since $(y-x)\cdot\nu(y)=O(|x-y|^2)$. Applying the divergence theorem in $y$ on $K\setminus B_\eps(x)$ to $((x-y)\cdot\nu(x))(y-x)|x-y|^{-n-s}$, we obtain
\begin{eqnarray}
 (1-s)q_s(x)=\int_{\p K}c|x-y|
 \frac{(y-x)\cdot\nu(y)}{|x-y|^{n+s}} \mathrm{d}\s_y .
 \label{eq:boundary}
\end{eqnarray}

For a regular point $x\in\p K$ and $\theta\in\SS^{n-1}$ with $\theta\cdot\nu(x)<0$, let $\ell_x(\theta)$ be the length of the chord of $K$ starting at $x$ in the direction $\theta$, namely $\ell_x(\theta) = \mathcal{H}^1(K\cap(x+\mathbb{R}\theta))$. By convexity, $K$ is contained in the supporting half space $P_x\coloneqq \{y\in\RR^n:(y-x)\cdot\nu(x)\leq0\}$. Since the fractional mean curvature of $P_x$ vanishes, using polar coordinates centered at $x$, we rewrite $H_s$ as 
\begin{eqnarray} \label{eq:chords}
 H_s(x)&=&2s\int_{P_x\setminus K}  \frac{\mathrm{d}y}{|x-y|^{n+s}} = 2s\int_{\{\theta\cdot\nu(x)<0\}}
 \int_{\ell_x(\theta)}^{+\infty} 
 \frac{\mathrm{d}t}{t^{1+s}}\mathrm{d}\theta \notag\\&= & 2\int_{\{\theta\cdot\nu(x)<0\}}
 \ell_x(\theta)^{-s}\mathrm{d}\theta = \int_{\SS^{n-1}} \ell_x(\theta)^{-s} \d\theta, 
\end{eqnarray} where we used $\ell_x(\theta)=\ell_x(-\theta)$ in the last equality. 
In particular, for $K=B_R$ and $x\in\p B_R$, we see that  $\ell_x(\theta)= 2R |\theta\cdot\nu(x)|$. Together with \eqref{eq:chords}, we derive 
\begin{eqnarray}
 H_s^{B_R}
 =\frac{2^{1-s}\pi^{(n-1)/2}\Gamma((1-s)/2)}
 {\Gamma((n-s)/2)}R^{-s}.
 \label{eq:ball}
\end{eqnarray}

\begin{lem}\label{lem:continuity}
Let $K\subset \RR^n$ be a convex body, then $H_s\in L^1(\p K)$. If convex bodies $K_j$ converge to $K$ in  Hausdorff distance, then $I_s(K_j)\to I_s(K)$ and $|\p K_j|\to|\p K|$ as $j\to+\infty$. 
\end{lem}
\begin{proof}
In view of \eqref{eq:chords}, and by taking $g\equiv1$ in \cite[Eq.~(2.3)]{XYZZ23}, we obtain
\begin{eqnarray*}
 I_s(K)=\frac{|\SS^{n-1}|}{1-s}F_{1-s}(K,\SS^{n-1}),
 \qquad \text{ and } \qquad |\p K|=F_1(K,\SS^{n-1}),
\end{eqnarray*}
where $F_q(K,\cdot)$ is the chord measure of order $q$, see \cite[Section 4]{lxyz}. Since $H_s$ is nonnegative, the first assertion follows from \cite[Theorem 4.3]{lxyz} and the second assertion follows from \cite[Theorem 2.2]{XYZZ23}.
\end{proof}
\begin{lem}
Let $K\subset\RR^n$ be a bounded smooth domain. Then
    \begin{eqnarray}
 \int_{\p K}Hq_s \mathrm{d}\s= \iint (1+\nu(x)\cdot\nu(y))\frac{(y-x)\cdot\nu(y)}{|x-y|^{n+s}} \mathrm{d}\s_y \mathrm{d}\s_x .\label{eq:trace}
\end{eqnarray}
Moreover,
\begin{eqnarray}
 &&\frac{1}{n+s}\left((n-1)I_s(K)-(n-s)\int_{\p K}Hq_s \mathrm{d}\s\right)\notag  \\
& = & \iint\left(1-\nu(x)\cdot\nu(y)-2\frac{((x-y)\cdot\nu(x))((y-x)\cdot\nu(y))}{|x-y|^2}\right) \frac{(y-x)\cdot\nu(y)}{|x-y|^{n+s}} \mathrm{d}\s_y \mathrm{d}\s_x . \label{eq:defect}
\end{eqnarray}
If assume further $K$ is convex, then
\begin{eqnarray}
 (n-1)I_s(K)-(n-s)\int_{\p K}Hq_s \mathrm{d}\s
 \geq 0.
 \label{eq:nonnegative}
\end{eqnarray}
\end{lem}
\begin{proof}
We start proving the integral identity \eqref{eq:trace}. Indeed, by applying the divergence theorem to the vector field $\int_K(x-y)(|x-y|^2+\eps^2)^{-(n+s)/2} \mathrm{d}y$. Its normal component converges to $q_s$ by \eqref{eqn-defn-q-s}. Transferring the derivatives in $x$ to $y$ and letting $\eps\downarrow0$, we obtain
\begin{eqnarray}
 \int_{\p K}Hq_s \mathrm{d}\s
= \iint\frac{(y-x)\cdot\nu(y)}{|x-y|^{n+s}}
  \mathrm{d}\s_y \mathrm{d}\s_x +\iint\frac{((x-y)\cdot\nu(x))(\nu(x)\cdot\nu(y))}
 {|x-y|^{n+s}} \mathrm{d}\s_y \mathrm{d}\s_x .
 \label{eq:trace-parts}
\end{eqnarray}
Interchanging $x$ and $y$ in the second integral of
\eqref{eq:trace-parts} proves \eqref{eq:trace}.

\medskip 
We next turn to show \eqref{eq:defect}. For fixed $y$, by taking the tangential divergence in $x$, we have
\begin{eqnarray}
 && \dive_{\p K,x}\left(\frac{(y-x)\cdot\nu(y)}{|x-y|^{n+s}}\big(x-y-((x-y)\cdot\nu(x))\nu(x)\big)\right)\notag  \\
 &=&  \frac{(y-x)\cdot\nu(y)}{|x-y|^{n+s}}\big((n+s)c^2-s-H(x)c|x-y|\big) +\frac{(x-y)\cdot\nu(x)}{|x-y|^{n+s}}\nu(x)\cdot\nu(y).
 \label{eq:tangential-div}
\end{eqnarray} 
Integrating \eqref{eq:tangential-div} first in $x\in \p K$ and then in $y\in \p K$,
we obtain
\begin{eqnarray}
 &&(n+s)\iint c^2
 \frac{(y-x)\cdot\nu(y)}{|x-y|^{n+s}}
 \mathrm{d}\s_y\mathrm{d}\s_x =s\iint\frac{(y-x)\cdot\nu(y)}{|x-y|^{n+s}}
 \mathrm{d}\s_y\mathrm{d}\s_x \nonumber\\
 &&+\iint H(x)
 \frac{((x-y)\cdot\nu(x))((y-x)\cdot\nu(y))}
 {|x-y|^{n+s}}
 \mathrm{d}\s_y\mathrm{d}\s_x \nonumber\\
 &&-\iint
 \frac{((x-y)\cdot\nu(x))(\nu(x)\cdot\nu(y))}
 {|x-y|^{n+s}}
 \mathrm{d}\s_y\mathrm{d}\s_x .
 \label{eq:moment-pre}
\end{eqnarray}
By \eqref{eq:boundary-0} and \eqref{eq:boundary}, the first two
terms on the right-hand side of \eqref{eq:moment-pre} are equal to
$\frac{s}{2}I_s(K)$ and
$(1-s)\int_{\p K}Hq_s\mathrm{d}\s$, respectively.
For the last term, interchanging $x$ and $y$ and using
\eqref{eq:trace} and \eqref{eq:boundary-0}, we have
\begin{eqnarray*}
 &&\iint
 \frac{((x-y)\cdot\nu(x))(\nu(x)\cdot\nu(y))}
 {|x-y|^{n+s}}
 \mathrm{d}\s_y\mathrm{d}\s_x =\iint(\nu(x)\cdot\nu(y))
 \frac{(y-x)\cdot\nu(y)}{|x-y|^{n+s}}
 \mathrm{d}\s_y\mathrm{d}\s_x \\
 &=&\iint(1+\nu(x)\cdot\nu(y))
 \frac{(y-x)\cdot\nu(y)}{|x-y|^{n+s}}
 \mathrm{d}\s_y\mathrm{d}\s_x-\frac12 I_s(K)=\int_{\p K}Hq_s\mathrm{d}\s-\frac12 I_s(K).
\end{eqnarray*}
Substituting these identities into \eqref{eq:moment-pre}, we conclude 
\begin{eqnarray}
 &&(n+s)\iint c^2
 \frac{(y-x)\cdot\nu(y)}{|x-y|^{n+s}}
 \mathrm{d}\s_y\mathrm{d}\s_x =\frac{s}{2}I_s(K)
 +(1-s)\int_{\p K}Hq_s\mathrm{d}\s
\notag \\&& -\left(\int_{\p K}Hq_s\mathrm{d}\s-\frac12 I_s(K)\right) = \frac{1+s}{2}I_s(K)
 -s\int_{\p K}Hq_s\mathrm{d}\s .
 \label{eq:moment}
\end{eqnarray}
Interchanging $x$ and $y$ in \eqref{eq:moment}, we obtain
\begin{eqnarray}
 &&(n+s)\iint
 \frac{((x-y)\cdot\nu(x))((y-x)\cdot\nu(y))^2}
 {|x-y|^{n+s+2}}
 \mathrm{d}\s_y\mathrm{d}\s_x \nonumber\\
 &=&(n+s)\iint
 \frac{((x-y)\cdot\nu(x))^2((y-x)\cdot\nu(y))}
 {|x-y|^{n+s+2}}
 \mathrm{d}\s_y\mathrm{d}\s_x \notag \\&=& \frac{1+s}{2}I_s(K)
 -s\int_{\p K}Hq_s\mathrm{d}\s .
 \label{eq:moment-sym}
\end{eqnarray}
On the other hand, by \eqref{eq:boundary-0} and \eqref{eq:trace}, 
\begin{eqnarray}
 &&\iint(1-\nu(x)\cdot\nu(y))
 \frac{(y-x)\cdot\nu(y)}{|x-y|^{n+s}}
 \mathrm{d}\s_y\mathrm{d}\s_x \nonumber\\
 &=&2\iint\frac{(y-x)\cdot\nu(y)}{|x-y|^{n+s}}
 \mathrm{d}\s_y\mathrm{d}\s_x  -\iint(1+\nu(x)\cdot\nu(y))
 \frac{(y-x)\cdot\nu(y)}{|x-y|^{n+s}}
 \mathrm{d}\s_y\mathrm{d}\s_x \nonumber\\
 &=&I_s(K)-\int_{\p K}Hq_s\mathrm{d}\s .
 \label{eq:trace-difference}
\end{eqnarray}
Combining \eqref{eq:moment-sym} with \eqref{eq:trace-difference}, we obtain
\begin{eqnarray*}
 &&(n+s)\iint\left(1-\nu(x)\cdot\nu(y)
 -2\frac{((x-y)\cdot\nu(x))((y-x)\cdot\nu(y))}
 {|x-y|^2}\right) 
 \frac{(y-x)\cdot\nu(y)}{|x-y|^{n+s}}
 \mathrm{d}\s_y\mathrm{d}\s_x\\
 &=&(n+s)\left(I_s(K)-\int_{\p K}Hq_s\mathrm{d}\s\right)
 -2\left(\frac{1+s}{2}I_s(K)
 -s\int_{\p K}Hq_s\mathrm{d}\s\right)\\
 &=&(n-1)I_s(K)-(n-s)\int_{\p K}Hq_s\mathrm{d}\s ,
\end{eqnarray*}
which proves the assertion \eqref{eq:defect}.

\medskip 
We finally show that the expression in parentheses in the integrand of \eqref{eq:defect} is nonnegative if $K$ is convex. Indeed, a direct computation implies 
\begin{eqnarray}
&&1-\nu(x)\cdot\nu(y)
 -2\frac{((x-y)\cdot\nu(x))((y-x)\cdot\nu(y))}
 {|x-y|^2}
\notag \\&& =  \frac12\left|
 \nu(x)-\nu(y)
 -2\frac{(y-x)\cdot\nu(y)}{|x-y|^2}(x-y)
 \right|^2  \geq 0.
 \label{eq:square}
\end{eqnarray}
If $K$ is convex, we also have $(y-x)\cdot\nu(y)\geq0$. Together with \eqref{eq:square}, this proves \eqref{eq:nonnegative} by \eqref{eq:defect}. This completes the proof.\end{proof}

\section{Proof of main theorem}\label{sec:application}
\subsection{Monotonicity}
We begin by recalling the evolution equations for the surface area measure $\d \s$ and the fractional mean curvature $H_s$ along flow:
\begin{eqnarray}\label{eq-V-flow}
    \p_t x (\cdot,t) = V \nu(\cdot,t),
\end{eqnarray} 
\begin{lem}
 Let $\{\p K_t=x(\SS^{n-1},t) \}_{t\geq 0} $ be the smooth solution of flow \eqref{eq-V-flow}, then 
    \begin{enumerate}[label=(\arabic*), leftmargin=*, labelindent=0pt]
    \item The surface area measure satisfies:
    \begin{eqnarray}\label{eqn-1st-vf-area}
        \p_t \d\s  =  V H \d\s .
    \end{eqnarray}
 \item  The fractional mean curvature $H_s$ satisfies
\begin{eqnarray}\label{eqn-1st-vf-H-s}
    \p_t H_s(x)=-2s \operatorname{P.V.}  \int_{\p K_t} \frac{V(y)-V(x) \nu (y)\cdot \nu(x)  }{|y-x|^{n+s}} d\s_y  . 
\end{eqnarray}
   \end{enumerate}
   \end{lem}  
Statement (1) is classical. For a proof of (2); see, e.g.,   \cite[Theorem 13: Eq. (4.30)]{Saez-Valdinoci-cag-2019}.

 Next,  we derive a fractional higher-order Minkowski formula, which will play a crucial role in the sequel and may also be of independent interest.
\begin{lem}\label{lemma:minkowski-formula}
    Let $K\subset\RR^n$ be a bounded smooth domain. Then
\begin{eqnarray}
\int_{\p K} (-2s) \int_{\p K}  \frac{u(y)(1-\nu(y)\cdot \nu(x))}{|x-y|^{n+s}} \d\s_xd\s_y+ \int_{\p K }H_s H u \d\s=(n-1-s)\int_{\p K} H_s\d\s.
 \label{eq:variation-dilation}
\end{eqnarray}
\end{lem}
\begin{proof}
    The proof is based on a simple scaling argument. Indeed,  let $x\in \p K$ and  $\lambda > 0$, denote the scaling $K_\lambda\coloneqq \lambda K$, then  $x_\lambda\coloneqq \lambda x\in \p K_\lambda,$ and $H_s(x_\lambda)= \lambda^{-s} H_s(x),$  it yields
\begin{eqnarray*}
\int_{\p K_\lambda} H_s \d\s =\lambda^{n-1-s} \int_{\p K} H_s  \d\s 
\end{eqnarray*}
Differentiating with respect to $\lambda$ at $\lambda=1$, we obtain
\begin{eqnarray}\label{eqn-1st-total-qH}
    \frac{d}{d\lambda}\bigg|_{\lambda=1} \int_{\p K_\lambda} H_s \d\s =(n-1-s) \int_{\p K} H_s \d\s
\end{eqnarray}
On the other hand, the scaling has the normal speed $V\coloneqq   x\cdot \nu(x) =u$; using  \eqref{eqn-1st-vf-area} and \eqref{eqn-1st-vf-H-s}, we derive   
\begin{eqnarray*}
  &&  \frac{d}{d\lambda}\bigg|_{\lambda=1}   \int_{\p E_\lambda} H_s \d\s  =  \int_{\p K} (-2s) \int_{\p K}  \frac{u(y)(1-\nu(y)\cdot \nu(x))}{|x-y|^{n+s}} \d\s_xd\s_y+ \int_{\p K }H_s H u \d\s,
\end{eqnarray*}together with \eqref{eqn-1st-total-qH}, then the assertion \eqref{eq:variation-dilation} follows. 
\end{proof}
\begin{rem}
We point out that \eqref{eq:variation-dilation} is a natural fractional analogue of the classical higher-order Minkowski formula; see, e.g., \cite[Proposition 2.5 with $k=1$]{GL15}. Indeed, using \cite[Lemma A.4]{Davila-delPino0-Weijuncheng-2018-JDG}, as $s \to 1^-$, we have 
\begin{eqnarray*}
2(1-s) \int_{\partial K} \frac{1-\langle \nu(x),\nu(y)\rangle}{|y-x|^{n+s}} \d\s_x
\to \frac {|\SS^{n-2}|} {n-1}  |A|^2(y), \qquad y\in \p K.
\end{eqnarray*} 
Together with \eqref{eq:limit-classical}, multiplying \eqref{eq:variation-dilation} by $1-s$ and letting $s\to1^-$,
we derive from \eqref{eq:variation-dilation} that 
\begin{eqnarray}
 2\int_{\p K } u \sum_{i<j}\kappa_i\kappa_j \d\s=   \int_{\p K} u (H^2-|A|^2) \d\s= (n-2)\int_{\p K} H \d\s. 
\end{eqnarray}
\end{rem}

Now we are ready to show the key monotonicity property of $I_s(K_t)$ in \eqref{eq:defn-H-s-total} along flow \eqref{eq:local}.
\begin{prop}\label{prop:monotonicity}
Let $K_t$ be a smooth strictly convex solution of flow \eqref{eq:local}. Then its surface area $|\p K_t|$ is preserved, and $I_s(K_t)$ is monotone non-increasing. The monotonicity is strict unless $K_t$ is a ball. More precisely, 
\begin{eqnarray}
 -\frac{\mathrm{d}}{\mathrm{d}t}I_s(K_t) \geq \frac{s(1+s)}{(n-1)(n+s)}\left((n-1)I_s(K_t)-(n-s)\int_{\p K_t}Hq_s \mathrm{d}\s\right)\geq 0.\label{eq:decrease}
\end{eqnarray}
\end{prop}

\begin{proof}
Along flow \eqref{eq:local}, using \eqref{eqn-1st-vf-area} and the classical Minkowski formula, we get 
\begin{eqnarray}
 \frac{\mathrm{d}}{\mathrm{d}t}|\p K_t|
=\int_{\p K_t}HV \mathrm{d}\s
 =(n-1)|\p K_t|-\int_{\p K_t}Hu \mathrm{d}\s=0 .
 \label{eq:local-area}
\end{eqnarray}Hence the area is preserved along flow \eqref{eq:local}. 
We next turn to prove \eqref{eq:decrease} and divide its proof into four steps. 

\medskip 
 \noindent\textit{Step 1. First variation of $I_s(K_t)$.} For a general normal speed $V$ in \eqref{eq-V-flow}, by \eqref{eqn-1st-vf-area} and \eqref{eqn-1st-vf-H-s},  
\begin{eqnarray}
 \frac{d}{dt} I_s(K_t)=\int_{\p K}HH_sV \mathrm{d}\s
 -2s\iint\frac{V(x)(1-\nu(x)\cdot\nu(y))}{|x-y|^{n+s}} 
 \mathrm{d}\s_y \mathrm{d}\s_x .
 \label{eq:variation}
\end{eqnarray} 
Inserting the speed $V=\frac{n-1} H-u$ into \eqref{eq:variation} and using the fractional Minkowski formula  \eqref{eq:variation-dilation}, we obtain along \eqref{eq:local} that 
\begin{eqnarray}
 -\frac1{2s}\frac{\mathrm{d}}{\mathrm{d}t}I_s(K_t)
=\iint\frac{(n-1)(1-\nu(x)\cdot\nu(y))}
 {H(x)|x-y|^{n+s}} \mathrm{d}\s_y \mathrm{d}\s_x-\frac{I_s(K_t)}2 .
 \label{eq:raw}
\end{eqnarray} 

\medskip
 \noindent\textit{Step 2. A lower bound for \eqref{eq:raw}.} For two distinct points $x,y\in\p K_t$, we denote 
\begin{eqnarray}
 Y\coloneqq Y(x,y)=\frac{H(x)|x-y|}{2(n-1)c(x,y)} .
 \label{eqn:defn-Y}
\end{eqnarray} 
Positive principal curvatures and compactness imply that
$c(x,y)\asymp |x-y|$ near the diagonal. Away from the diagonal $c$ is bounded below by a positive constant. Thus $Y$ and $1/Y$ are bounded. By strict convexity and \eqref{eq:square}, we see 
\begin{eqnarray}
 0<\frac{((x-y)\cdot\nu(x))((y-x)\cdot\nu(y))}{|x-y|^2}
\leq\frac{1-\nu(x)\cdot\nu(y)}2\leq1 .
 \label{eq:log-order}
\end{eqnarray} By the increasing monotonicity of $\log t-t$ for $t\in(0,1]$, it follows from \eqref{eq:log-order} that
\begin{eqnarray}
 &&\log\frac{1-\nu(x)\cdot\nu(y)}{2}
 -\frac{1-\nu(x)\cdot\nu(y)}{2} \notag\\
 &\geq&\log\frac{((x-y)\cdot\nu(x))((y-x)\cdot\nu(y))}{|x-y|^2}
 -\frac{((x-y)\cdot\nu(x))((y-x)\cdot\nu(y))}{|x-y|^2}.\label{eqn:ineq-log-t}
\end{eqnarray}
On the other hand, in view of  \eqref{eqn:defn-c} and \eqref{eqn:defn-Y}, by using $ t-1\geq \log t$ for $t\in(0,+\infty)$ and \eqref{eqn:ineq-log-t}, we obtain
\begin{eqnarray}
 && \frac{(n-1)(1-\nu(x)\cdot\nu(y))}
 {H(x)((y-x)\cdot\nu(y))}-1+\log Y   \geq \log\frac{(n-1)(1-\nu(x)\cdot\nu(y))}
 {H(x)((y-x)\cdot\nu(y))}
 +\log Y\notag\\
 &=&\log\frac{(1-\nu(x)\cdot\nu(y))|x-y|^2}
 {2((x-y)\cdot\nu(x))((y-x)\cdot\nu(y))}\notag\\
 &=&\log\frac{1-\nu(x)\cdot\nu(y)}{2}
 -\log\frac{((x-y)\cdot\nu(x))((y-x)\cdot\nu(y))}{|x-y|^2}\notag\\
 &\geq&\frac{1-\nu(x)\cdot\nu(y)}{2}
 -\frac{((x-y)\cdot\nu(x))((y-x)\cdot\nu(y))}{|x-y|^2}.
 \label{eq:log}
\end{eqnarray} 
Now we use \eqref{eq:boundary-0} to rewrite the term $I_s(K_t)/2$
in \eqref{eq:raw}, and applying \eqref{eq:log} and then
\eqref{eq:defect}, we obtain
\begin{eqnarray}
 -\frac1{2s}\frac{\mathrm{d}}{\mathrm{d}t}I_s(K_t)
 &=&\iint\left(
 \frac{(n-1)(1-\nu(x)\cdot\nu(y))}
 {H(x)((y-x)\cdot\nu(y))}-1\right)
 \frac{(y-x)\cdot\nu(y)}{|x-y|^{n+s}}
 \mathrm{d}\s_y\mathrm{d}\s_x \notag \\
 &\geq&\iint\left(
 \frac{1-\nu(x)\cdot\nu(y)}{2}
 -\frac{((x-y)\cdot\nu(x))((y-x)\cdot\nu(y))}
 {|x-y|^2}\right)\notag \\
 &&\cdot\frac{(y-x)\cdot\nu(y)}{|x-y|^{n+s}}
 \mathrm{d}\s_y\mathrm{d}\s_x
 -\iint\log Y\frac{(y-x)\cdot\nu(y)}{|x-y|^{n+s}}
 \mathrm{d}\s_y\mathrm{d}\s_x \notag \\
 &=&\frac1{2(n+s)}
 \left((n-1)I_s(K_t)
 -(n-s)\int_{\p K_t}Hq_s\mathrm{d}\s\right)\notag \\
 &&-\iint\log Y\frac{(y-x)\cdot\nu(y)}{|x-y|^{n+s}}
 \mathrm{d}\s_y\mathrm{d}\s_x .
 \label{eq:variation-lower}
\end{eqnarray}

\medskip
 \noindent\textit{Step 3. Estimate of the logarithmic term in \eqref{eq:variation-lower}. } 
 For fixed $x\in\p K$, by strict convexity, the map
 \begin{eqnarray*}
\theta:   & \p K\setminus\{x\} & \longrightarrow   \SS^{n-1}_+\coloneqq \{\theta\in\SS^{n-1}:\theta\cdot\nu(x)<0\}
   \\&y &\longmapsto\theta (y)\coloneqq \frac{y-x}{|y-x|}, 
 \end{eqnarray*} is a diffeomorphism. 
Since
$\mathrm{d}\theta=\frac{(y-x)\cdot\nu(y)}{|x-y|^n}
\mathrm{d}\s_y$, it follows from \eqref{eqn:defn-Y} that
\begin{eqnarray}
 Y^s\frac{(y-x)\cdot\nu(y)}{|x-y|^{n+s}}\mathrm{d}\s_y
 =\left(\frac{H(x)}{2(n-1)}\right)^s
 c^{-s}\mathrm{d}\theta , 
 \label{eq:variation-projection}
\end{eqnarray}where $c= -\theta\cdot\nu(x)$ by \eqref{eqn:defn-c}. 
Using spherical coordinates at the pole $-\nu(x)$ and the recurrence formula for the beta function $\mathrm{B}(\cdot,\cdot)$, we compute
\begin{eqnarray*}
 \frac{ \int_{\{\theta\cdot\nu(x)<0\}}
 c^{2-s}\mathrm{d}\theta}
 { \int_{\{\theta\cdot\nu(x)<0\}}
 c^{-s}\mathrm{d}\theta}
=\frac{ \int_0^1
 t^{2-s}(1-t^2)^{\frac{n-3}{2}}\mathrm{d}t}
 { \int_0^1
 t^{-s}(1-t^2)^{\frac{n-3}{2}}\mathrm{d}t}
= \frac{\mathrm{B}\left(\frac{3-s}{2},\frac{n-1}{2}\right)}
 {\mathrm{B}\left(\frac{1-s}{2},\frac{n-1}{2}\right)}
 =\frac{1-s}{n-s}.
\end{eqnarray*}
Combining this with \eqref{eq:variation-projection}
and integrating in $x$, we obtain
\begin{eqnarray}
 &&\iint\left(1-\frac{n-s}{1-s}c^2\right)Y^s
 \frac{(y-x)\cdot\nu(y)}{|x-y|^{n+s}}
 \mathrm{d}\s_y\mathrm{d}\s_x\notag \\
 &=&\int_{\p K}\left(\frac{H(x)}{2(n-1)}\right)^s
 \int_{\{\theta\cdot\nu(x)<0\}}
 \left(c^{-s}-\frac{n-s}{1-s}c^{2-s}\right)
 \mathrm{d}\theta\mathrm{d}\s_x=0.
 \label{eq:beta} 
\end{eqnarray}
Also, by the definition of $Y$ in \eqref{eqn:defn-Y} and \eqref{eq:boundary}, we get 
\begin{eqnarray}
 \iint c^2Y \frac{(y-x)\cdot\nu(y)}{|x-y|^{n+s}}
 \mathrm{d}\s_y \mathrm{d}\s_x
 = \frac{1-s}{2(n-1)}\int_{\p K}Hq_s \mathrm{d}\s .
 \label{eq:variation-linear}
\end{eqnarray}

Since $s\in(0, 1)$, there holds 
\begin{eqnarray}
 s\log Y \leq Y^s-1\leq s(Y-1),
 \label{eq:variation-concavity}
\end{eqnarray} with equality in either inequality only for $Y=1$. Integrating the first inequality in
\eqref{eq:variation-concavity} and using
\eqref{eq:boundary-0} and then \eqref{eq:beta}, we obtain
\begin{eqnarray}
 &&\iint\log Y
 \frac{(y-x)\cdot\nu(y)}{|x-y|^{n+s}}
 \mathrm{d}\s_y\mathrm{d}\s_x \leq \frac1s\iint(Y^s-1)
 \frac{(y-x)\cdot\nu(y)}{|x-y|^{n+s}}
 \mathrm{d}\s_y\mathrm{d}\s_x\notag \\
 &=&\frac1s\iint Y^s
 \frac{(y-x)\cdot\nu(y)}{|x-y|^{n+s}}
 \mathrm{d}\s_y\mathrm{d}\s_x-\frac{I_s(K)}{2s}\notag \\
 &=&\frac{n-s}{s(1-s)}\iint c^2Y^s
 \frac{(y-x)\cdot\nu(y)}{|x-y|^{n+s}}
 \mathrm{d}\s_y\mathrm{d}\s_x-\frac{I_s(K)}{2s}.
 \label{eq:variation-log-first}
\end{eqnarray}
On the other hand, by \eqref{eq:variation-linear} and the second inequality in
\eqref{eq:variation-concavity}, we have
\begin{eqnarray}
 &&\iint c^2Y^s
 \frac{(y-x)\cdot\nu(y)}{|x-y|^{n+s}}
 \mathrm{d}\s_y\mathrm{d}\s_x \leq \iint c^2(1-s+sY)
 \frac{(y-x)\cdot\nu(y)}{|x-y|^{n+s}}
 \mathrm{d}\s_y\mathrm{d}\s_x\notag \\
\notag \\
 &=&(1-s)\iint c^2
 \frac{(y-x)\cdot\nu(y)}{|x-y|^{n+s}}
 \mathrm{d}\s_y\mathrm{d}\s_x
 +\frac{s(1-s)}{2(n-1)}
 \int_{\p K}Hq_s\mathrm{d}\s .
 \label{eq:variation-log-second}
\end{eqnarray}
Inserting \eqref{eq:variation-log-second} into
\eqref{eq:variation-log-first} and using \eqref{eq:moment},
we conclude that
\begin{eqnarray}
 &&\iint\log Y
 \frac{(y-x)\cdot\nu(y)}{|x-y|^{n+s}}
 \leq \frac{n-s}{s}\iint c^2
 \frac{(y-x)\cdot\nu(y)}{|x-y|^{n+s}}
  -\frac{I_s(K)}{2s}
 +\frac{n-s}{2(n-1)}\int_{\p K}Hq_s\mathrm{d}\s \notag \\ &=&\frac{n-s}{s(n+s)} \left(\frac{1+s}{2}I_s(K) -s\int_{\p K}Hq_s\mathrm{d}\s\right) -\frac{I_s(K)}{2s} +\frac{n-s}{2(n-1)}\int_{\p K}Hq_s\mathrm{d}\s
\notag \\ &=&\frac{n-2-s}{2(n-1)(n+s)} \left((n-1)I_s(K)-(n-s)\int_{\p K}Hq_s\mathrm{d}\s\right).
 \label{eq:logint}
\end{eqnarray}

\medskip
 \noindent\textit{Step 4. Completion of the proof.}
Inserting \eqref{eq:logint} into \eqref{eq:variation-lower}, and using
\begin{eqnarray}
 2s\left(\frac1{2(n+s)}-\frac{n-2-s}{2(n-1)(n+s)}\right)
 = \frac{s(1+s)}{(n-1)(n+s)} ,\notag 
\end{eqnarray}
we obtain the first inequality in \eqref{eq:decrease}. The second inequality follows directly from \eqref{eq:nonnegative}.

\medskip 
If $\frac{\mathrm{d}}{\mathrm{d}t}I_s(K_t)=0$, then equality holds throughout \eqref{eq:logint}. By strict convexity, $(y-x)\cdot\nu(y)>0$ for $x\ne y$. Hence \eqref{eq:variation-concavity} and continuity yield $Y=1$ for all $x\ne y$. Fixing $x$ and completing the square yields 
\begin{eqnarray}
 \left|y-\left(x-\frac{n-1}{H(x)}\nu(x)\right)\right|^2
=\left(\frac{n-1}{H(x)}\right)^2,\qquad y\in\p K.\notag 
\end{eqnarray}
This implies that $\p K$ is a sphere. Conversely, on a sphere \eqref{eq:local-area} yields $\int_{\p K}V \mathrm{d}\s=0$ since $H$ is constant. By rotational symmetry, the coefficient of $V(x)$ in \eqref{eq:variation} is constant, so the derivative vanishes. This completes the proof. 
\end{proof}
\begin{rem}
By tracing the proof above, we note that the monotonicity formula in Proposition \ref{prop:monotonicity} admits a more precise complete form with explicit nonnegative remainder terms. Indeed, for notational convenience, we denote 
\begin{eqnarray}\label{eqn:defn-Z-W}
 Z(x,y)\coloneqq \frac{2((x-y)\cdot\nu(x))((y-x)\cdot\nu(y))}
 {(1-\nu(x)\cdot\nu(y))|x-y|^2}, \qquad
 W(x,y)\coloneqq \frac{(y-x)\cdot\nu(y)}{|x-y|^{n+s}}.
\end{eqnarray}
By the strict convexity and \eqref{eq:square}, we have 
\begin{eqnarray}\label{eqn:range-Z-W}
    0<Z\leq1,\qquad \text{ and } \quad  W\geq 0.
\end{eqnarray}
Notice that
\begin{eqnarray*}
 \frac{(n-1)(1-\nu(x)\cdot\nu(y))}
 {H(x)((y-x)\cdot\nu(y))}-1=\frac{1}{YZ}-1=\frac{(Z-Y^{-1/2})^2}{Z}
 +1-Z+2(Y^{-1/2}-1), 
\end{eqnarray*}and
\begin{eqnarray*}
 \frac{1-\nu(x)\cdot\nu(y)}{2}(1-Z)
 =\frac14\left|\nu(x)-\nu(y)
 -2\frac{(x-y)\cdot\nu(x)}{|x-y|^2}(x-y)\right|^2.
\end{eqnarray*}
Substituting this identity into \eqref{eq:raw} and using
\eqref{eq:boundary-0}, \eqref{eq:defect}, \eqref{eq:beta},
\eqref{eq:variation-linear} and \eqref{eq:moment}, we obtain, we obtain
\begin{eqnarray}
 &&-\frac{1}{2s}\frac{\mathrm{d}}{\mathrm{d}t}I_s(K_t)
=\frac{1+s}{4(n-1)}
 \iint\left|\nu(x)-\nu(y)
 -2\frac{(x-y)\cdot\nu(x)}{|x-y|^2}(x-y)\right|^2
 W\mathrm{d}\s_y\mathrm{d}\s_x\notag \\
 &&+\iint\left(
 \frac{1+\nu(x)\cdot\nu(y)}{2}(1-Z)
 +\frac{(Z-Y^{-1/2})^2}{Z}\right)
 W\mathrm{d}\s_y\mathrm{d}\s_x\notag \\
 &&+\iint\left(
 \frac{Y^s+2sY^{-1/2}-1-2s}{s}
 +\frac{n-s}{s(1-s)}c^2(1-s+sY-Y^s)\right)
 W\mathrm{d}\s_y\mathrm{d}\s_x .
 \label{eq:exact-dissipation}
\end{eqnarray}
By the weighted arithmetic-geometric mean inequality, we have 
\begin{eqnarray*}
 Y^s+2sY^{-1/2}\geq1+2s,\qquad \text{ and } \qquad 
 1-s+sY\geq Y^s,
\end{eqnarray*}
with equality in either of the above cases if and only if $Y=1$. Hence, in view of \eqref{eqn:range-Z-W}, each integrand on the right hand side of \eqref{eq:exact-dissipation} is nonnegative.
Keeping only the first term in \eqref{eq:exact-dissipation} and using \eqref{eq:defect},
we recover \eqref{eq:decrease}.
\end{rem}

\begin{rem}\label{remark-local-limit-montonicity-formula}
We also note that \eqref{eq:exact-dissipation} is a natural fractional analogue of the monotonicity formula for the total mean curvature along flow \eqref{eq:local}; see, e.g., \cite[Proof of Theorem 2 with $k=1$]{GL09}. Indeed, by \eqref{eqn:defn-Y} and \eqref{eqn:defn-Z-W}, we have
\begin{eqnarray*}
 \frac{W}{YZ}=\frac{(n-1)(1-\langle\nu(x),\nu(y)\rangle)}
 {H(x)|y-x|^{n+s}} .
\end{eqnarray*}
Using \eqref{eq:boundary-0}, \eqref{eq:limit-classical} and \cite[Lemma A.2 and the proof of Lemma A.4]{Davila-delPino0-Weijuncheng-2018-JDG}, we obtain, as $s\to1^-$, uniformly for $x\in\p K_t$,
\begin{eqnarray*}
 2(1-s)\int_{\p K_t}\left(\frac{1}{YZ}-1\right)W \d\s_y
 \to\frac{|\SS^{n-2}|}{H(x)}
 \left(|A|^2(x)-\frac{H^2(x)}{n-1}\right).
\end{eqnarray*}
In view of \eqref{eq:raw}, the sum of the nonnegative terms on the right hand side of \eqref{eq:exact-dissipation} is precisely $\iint(\frac{1}{YZ}-1)W \d\s_y\d\s_x$. Hence, multiplying \eqref{eq:exact-dissipation} by $2s(1-s)$ and letting $s\to1^-$, we recover that 
\begin{eqnarray*}
 \frac{|\SS^{n-2}|}{n-1}\frac{\d}{\d t}\int_{\p K_t}H \d\s=\lim_{s\to1^-}(1-s)\frac{\d}{\d t}I_s(K_t) = -|\SS^{n-2}|\int_{\p K_t}\frac{1}{H}
 \left(|A|^2-\frac{H^2}{n-1}\right)\d\s \leq 0 .
\end{eqnarray*}
\end{rem}

\subsection{Proof of Theorem \ref{thm:sharp}}

\begin{proof}[Proof of Theorem \ref{thm:sharp}]

We begin by assuming that $K\coloneqq K_0$ is a smooth and strictly convex body. After a translation, we may assume that $0\in\operatorname{int}(K_0)$. For $n\geq2$, starting from $K_0$, the expanding inverse mean curvature flow with speed $(n-1)/H$ exists for all time $t\geq 0$, remains strictly convex and converges smoothly to a sphere after rescaling by $e^{-t}$, by Gerhardt \cite[Theorem 0.1]{Gerhardt1990} and also  Urbas \cite[Theorem 1.1(i)]{U91}. Indeed, such an expanding flow is equivalent to the rescaled normal speed being \eqref{eq:local}.  
By \eqref{eq:local-area}, we know that the limiting sphere has radius
$R\coloneqq (|\p K_0|/|\SS^{n-1}|)^{1/(n-1)}$. By integrating \eqref{eq:decrease} over $t\in[0, +\infty)$ and using Lemma \ref{lem:continuity} and \eqref{eq:ball}, we conclude
\begin{eqnarray}
&&  I_s(K)-I_s(B_1)\left(\frac{|\p K|}{|\SS^{n-1}|}\right)^{\frac{n-1-s}{n-1}} =I_s(K_0)-I_s(B_R)\left(\frac{|\p K_0|}{|\p B_R |}\right)^{\frac{n-1-s}{n-1}}  \notag  \\& \geq & \frac{s(1+s)}{(n-1)(n+s)}\int_0^{+\infty}   \left((n-1)I_s(K_t)-(n-s)\int_{\p K_t}Hq_s \mathrm{d}\s\right)\mathrm{d}t .\label{eq:deficit}
\end{eqnarray}
Together with \eqref{eq:nonnegative}, this proves \eqref{eq:sharp} for smooth strictly convex body case.

\medskip

\medskip
Assume now that $K$ is an arbitrary convex body. Up to a translation, we may assume that $0\in\operatorname{int}K$. By a standard approximation argument (see \cite[Section~3.4, p.~185]{Schneider14}), there exists a sequence of smooth strictly convex bodies $K_j$ converging to $K$ in the Hausdorff distance. In view of Lemma \ref{lem:continuity}, now applying \eqref{eq:deficit} to $K_j$ and letting $j\to +\infty$, we obtain \eqref{eq:sharp} for the general convex body.

\medskip
In order to prove the equality characterization in \eqref{eq:sharp}, we first estimate the Hausdorff distance $\mathrm{d}_H(K_t,K_0)$ for a smooth strictly convex solution $K_t$ of \eqref{eq:local} with $K_0\subset B_R$ for some $R>0$.  Using the inverse Gauss map parametrization and the Cauchy--Schwarz inequality, we obtain
\begin{eqnarray}\label{eq:support-evolution}
 -u\leq\p_t u =\frac{n-1}{H}-u  \leq\frac{1}{n-1}\sum_{i=1}^{n-1}\frac{1}{\kappa_i}-u  =\frac{1}{n-1}\De_{\SS^{n-1}}u,  \qquad  \text{ in } \SS^{n-1}\times [0, +\infty), 
\end{eqnarray}
where $u(\cdot, t)$ is the support function of $\p K_t$ and we use the simple fact that the eigenvalues of $\nabla_{\SS^{n-1}}^2u+u\mathrm{Id}$ are the principal radii of curvature.

For fixed $\xi\in\SS^{n-1}$. Since $K_0\subset B_R$, for any
$z\in\SS^{n-1}$ and $\eps>0$, we have
\begin{eqnarray}
 u(z,0)-u(\xi,0)
 \leq R|z-\xi|=R\sqrt{2(1-z\cdot \xi)}
 \leq\frac{R\eps}{2}+\frac{R}{\eps}(1-z\cdot\xi).
 \label{eq:support-initial}
\end{eqnarray}
Noticing that $\De_{\SS^{n-1}}(z\cdot\xi)=-(n-1)z\cdot\xi$, we deduce from \eqref{eq:support-evolution} that
\begin{eqnarray*}
 \left(\p_t-\frac{1}{n-1}\De_{\SS^{n-1}}\right)
 \left(u(z,t)+\frac{R}{\eps}e^{-t}z\cdot\xi\right)
 \leq0.
\end{eqnarray*}
By the maximum principle and using \eqref{eq:support-initial}, we derive
\begin{eqnarray*}
 u(\xi,t)+\frac{R}{\eps}e^{-t}
 \leq 
 \max_{z\in\SS^{n-1}}
 \left(u(z,0)+\frac{R}{\eps}z\cdot\xi\right) \leq  
 u(\xi,0)+\frac{R\eps}{2}+\frac{R}{\eps}.
\end{eqnarray*}
Taking $\eps\coloneqq \sqrt{2(1-e^{-t})}$ and using the first inequality in \eqref{eq:support-evolution}, we conclude that
\begin{eqnarray}
 e^{-t}u(\cdot,0)\leq u(\cdot,t)
 \leq u(\cdot,0)+R\sqrt{2(1-e^{-t})}.
 \label{eq:support-comparison}
\end{eqnarray}
In particular, by \eqref{eq:support-comparison},
\begin{eqnarray}
 \mathrm{d}_H(K_t,K_0)=\|u(\cdot,t)-u(\cdot,0)\|_{L^\infty(\SS^{n-1})} \leq  R\sqrt{2t}.
 \label{eq:hausdorff-flow}
\end{eqnarray}

Suppose that equality holds in \eqref{eq:sharp} for some $K\subset \RR^n$. Denote by $D(K)$ the double integral in \eqref{eq:defect}. Since equality holds in \eqref{eq:sharp}, by \eqref{eq:ball} and Lemma \ref{lem:continuity}, we may choose the  approximates $K_0^j$ of $K$ such that
\begin{eqnarray}
 0\leq I_s(K_0^j)-I_s(B_1) \left(\frac{|\p K_0^j|}{|\SS^{n-1}|}\right)^{\frac{n-1-s}{n-1}}  \leq\frac1{j^2}.
 \label{eq:deficit-vanishing}
\end{eqnarray}
Combining \eqref{eq:deficit-vanishing} with
\eqref{eq:deficit}, \eqref{eq:defect} and
\eqref{eq:nonnegative}, we obtain
\begin{eqnarray}
 \frac1{j^2} &\geq&\frac{s(1+s)}{(n-1)(n+s)} \int_0^{+\infty} \left((n-1)I_s(K_t^j) -(n-s)\int_{\p K_t^j}Hq_s \mathrm{d}\s\right)  \mathrm{d} t \notag \\
 &=&\frac{s(1+s)}{n-1}\int_0^{+\infty}
 D(K_t^j) \mathrm{d}t  \geq \frac{s(1+s)}{n-1}\int_0^{1/j}  D(K_t^j) \mathrm{d}t. \label{eq:defect-time-integral}
\end{eqnarray}
Hence, by averaging in \eqref{eq:defect-time-integral}, there exists some $t_j\in(0,1/j)$ such that
\begin{eqnarray}
 D(K_{t_j}^j) \leq j\int_0^{1/j}D(K_t^j) \mathrm{d}t
 \leq\frac{n-1}{s(1+s)j}\to0,\qquad \text{ as } j\to+\infty. 
 \label{eq:defect-vanishing}
\end{eqnarray}
Since $K_0^j\to K$ in the Hausdorff distance, there exists $R>0$, independent of $j$, such that $K_0^j\subset B_R$. By the triangle inequality, \eqref{eq:hausdorff-flow} and $0<t_j<1/j$, we obtain
\begin{eqnarray}
 \mathrm{d}_H(K_{t_j}^j,K) &\leq& 
R\sqrt{2t_j}+\mathrm{d}_H(K_0^j,K) \notag 
 \\&\leq& 
 R\sqrt{2/j}+\mathrm{d}_H(K_0^j,K)
 \to0\qquad\text{as }j\to\infty.\label{eq:time-convergence}
\end{eqnarray}

Since $0\in\operatorname{int}K$, we may write the double integrals defining $D(K_{t_j}^j)$ and $D(K)$ in radial coordinates $\{x\coloneqq \rho(\theta)\theta:\theta\in\SS^{n-1}\}$ for all sufficiently large $j$. By \eqref{eq:time-convergence}, the radial functions of $K^j_{t_j}$ converge uniformly, and its unit outward normals converge almost everywhere for $x\in\p K$.  By the convexity and \eqref{eq:square}, the integrands of $D(K)$ are nonnegative. In view of $\d\s_x=\rho^{n-1}(\theta)/(\theta\cdot\nu(x))\d \theta$, now we apply Fatou's lemma on $\SS^{n-1}\times\SS^{n-1}$, and using  \eqref{eq:defect-vanishing}, we conclude that 
\begin{eqnarray}
 0\leq D(K)\leq\liminf_{j\to\infty}D(K_{t_j}^j)=0.
 \label{eq:defect-zero}
\end{eqnarray}

By continuity at regular points, \eqref{eq:defect-zero} and \eqref{eq:square} imply that for any two distinct regular points $x,y\in\p K$,
\begin{eqnarray}
 \nu(x)-\nu(y)=\lambda_{xy}(x-y),\qquad \text{ where }\quad 
 \lambda_{xy}\coloneqq
 2\frac{(y-x)\cdot\nu(y)}{|x-y|^2}.
 \label{eq:normal-rigidity}
\end{eqnarray}
Indeed, if $\lambda_{xy}=0$, the two points share a supporting hyperplane and hence the same unit outward normal.

For any three noncollinear regular points $x,y,z\in \p K$, then \eqref{eq:normal-rigidity} yields
\begin{eqnarray*}
 (\lambda_{xy}-\lambda_{xz})(x-y)
 +(\lambda_{yz}-\lambda_{xz})(y-z)=0,
\end{eqnarray*}
which implies $\lambda_{xy}=\lambda_{xz}=\lambda_{yz}$. If $x,y,z$ are collinear, by density we may choose a regular point $w\in\p K$ outside the line through $x,y,z$. Applying the above argument to the triples $(x,y,w)$, $(x,z,w)$ and $(y,z,w)$, we  conclude that $$\lambda_{xy}\equiv\lambda , $$ for all distinct regular points $x,y\in\p K$.  Fixing a regular point $x\in\p K$, by \eqref{eq:normal-rigidity} we have
\begin{eqnarray}
 \nu(y)-\nu(x)=\lambda(y-x)
 \label{eq:normal-linear}
\end{eqnarray}
for every regular point $y\in\p K$. By taking the inner product of \eqref{eq:normal-linear} with $\nu(y)$ and integrating over $\p K$, we derive
\begin{eqnarray*}
 |\p K| =\int_{\p K}(1-\nu(x)\cdot\nu(y))\mathrm{d}\s_y=\lambda\int_{\p K}(y-x)\cdot\nu(y)\mathrm{d}\s_y =n\lambda|K|.
\end{eqnarray*}  Thus $\lambda=\frac{|\p K|}{n|K|}>0$. It follows from \eqref{eq:normal-linear} that \begin{eqnarray*}
 \left|y-\left(x-\frac{\nu(x)}{\lambda}\right)\right|^2= \frac1{\lambda^2}
 \left|\lambda(y-x)+\nu(x)\right|^2 = \frac1{\lambda^2}.
\end{eqnarray*}
By the density of regular points in $\p K$, we conclude that
\begin{eqnarray*}
 \left|y-\left(x-\frac{\nu(x)}{\lambda}\right)\right|^2
 =\frac1{\lambda^2},
 \qquad \forall~ y\in\p K.
\end{eqnarray*}
Hence $K$ is a ball. Conversely, every ball attains the equality in \eqref{eq:sharp} by using \eqref{eq:ball}. This completes the proof.
\end{proof}

\medskip 
\begin{proof} [Proof of Corollary \ref{cor:sharp-minkowski-ineq-fractional}]
Choose $R>0$ such that $|\p B_R|=|\p K|$. From Theorem \ref{thm:sharp} and \cite[Theorem 1.1]{Frank}, we conclude that
\begin{eqnarray*}
    I_s(K)\geq I_s(B_R), \qquad \text{ and } \qquad \mathrm{Per}_s(K)\leq \mathrm{Per}_s(B_R). 
\end{eqnarray*}
Together with the homogeneity, we derive
\begin{eqnarray}
 \frac{I_s(K)}{I_s(B_1)}
 \geq R^{n-1-s}
 =\left(\frac{\mathrm{Per}_s(B_R)}{\mathrm{Per}_s(B_1)}\right)^{\frac{n-1-s}{n-s}}
 \geq\left(\frac{\mathrm{Per}_s(K)}{\mathrm{Per}_s(B_1)}\right)^{\frac{n-1-s}{n-s}} . \label{eq:chain}
\end{eqnarray}
In view of $I_s(B_1)= (n-s)\mathrm{Per}_s(B_1)$, then we see that  \eqref{eq:chain} implies the desired result \eqref{eq:target}.
The first inequality in \eqref{eq:chain} is strict unless $K$ is a ball, by Theorem \ref{thm:sharp}. Hence we complete the proof.
\end{proof}
\bigskip

\noindent\textit{Acknowledgments.}
This work was initiated and partially carried out during L. Weng's visit to the University of Bologna in April 2026. He gratefully acknowledges the kind invitation and warm hospitality of the Department of Mathematics. 

\medskip
\noindent\textit{Disclosure of AI use.}
The authors developed the ideas of this work. AI tools were used to assist in exploring mathematical formulas and references. The authors independently verified all mathematical arguments, proofs, and references, and finalized the manuscript. They take full responsibility for the content of the manuscript.

\printbibliography
\end{document}